\documentclass[reqno,11pt]{amsart}
\usepackage[T1]{fontenc}
\usepackage[utf8]{inputenc}
\usepackage{lmodern}
\usepackage{amsmath,amssymb,amsthm,booktabs,enumitem}
\usepackage[letterpaper,textwidth=6.3in,textheight=9in,centering]{geometry}
\usepackage[hidelinks]{hyperref}
\numberwithin{equation}{section}
\newtheorem{thm}{Theorem}
\newtheorem{cor}[thm]{Corollary}
\newtheorem{prop}[equation]{Proposition}
\newtheorem{lem}[equation]{Lemma}
\theoremstyle{definition}
\newtheorem{rmk}[equation]{Remark}
\setlist[enumerate,1]{label=\textup{(\roman*)},leftmargin=2.2em}
\def\RR{{\mathbb R}}
\def\fg{{\mathfrak g}}\def\fn{{\mathfrak n}}\def\fa{{\mathfrak a}}\def\fm{{\mathfrak m}}\def\fq{{\mathfrak q}}\def\fk{{\mathfrak k}}
\def\scrS{{\mathcal S}}\def\scrD{{\mathcal D}}\def\scrL{{\mathcal L}}\def\scrE{{\mathcal E}}\def\scrY{{\mathcal Y}}
\DeclareMathOperator{\SL}{SL}\DeclareMathOperator{\Ad}{Ad}\DeclareMathOperator{\diag}{diag}\DeclareMathOperator{\spn}{span}
\newcommand{\norm}[1]{\lVert #1\rVert}
\newcommand{\abs}[1]{\lvert #1\rvert}
\newcommand{\bigabs}[1]{\bigl\lvert #1\bigr\rvert}
\newcommand{\Bigabs}[1]{\Bigl\lvert #1\Bigr\rvert}
\newcommand{\inn}[2]{\langle #1,#2\rangle}
\newcommand{\Am}{\overline{A^-}}
\title[Expanding translates of horospheres]{Expanding translates of horospheres and the decay of matrix coefficients}
\author{Samuel C. Edwards}
\date{31 December 2026}
\begin{document}
\begin{abstract}
Let $G$ be a connected semisimple Lie group with finite center and $\Gamma$ a lattice in $G$. We give a short proof that expanding translates of pieces of horospheres in $\Gamma\backslash G$ equidistribute with the same rate as the matrix coefficients of the translating elements decay. The result is uniform over a closed Weyl chamber, and the orders of the Sobolev norms depend only on the dimensions of $G$ and of a maximal compact subgroup of $G$.
\end{abstract}
\maketitle

\section{Introduction}

\subsection{Setup}
Let $G$ be a connected semisimple Lie group with finite center, $\Gamma$ a lattice in $G$, and $\mu$ the unique $G$-invariant Borel probability measure on $\Gamma\backslash G$. We let $\rho$ denote the right-regular representation of $G$ on $L^2(\Gamma\backslash G)$, i.e.
\begin{equation*}
\bigl(\rho(g)f\bigr)(x)=f(xg)\qquad(g\in G,\ x\in\Gamma\backslash G),
\end{equation*}
and $L^2_0(\Gamma\backslash G)$ the orthogonal complement of the constant functions. The norm and the inner product of $L^2(\Gamma\backslash G)$ are denoted $\norm\cdot$ and $\inn\cdot\cdot$. Let $K$ be a maximal compact subgroup of $G$.

Let $P=NAM$ be a proper parabolic subgroup of $G$ with a given Langlands decomposition. The Lie algebras of $G,K,N,A,M$ are denoted $\fg,\fk,\fn,\fa,\fm$, respectively. Let $\Sigma^+\subset\fa^*$ be the set of roots of $\fa$ on $\fn$, and for $\alpha\in\Sigma^+$ let $\fg_{\pm\alpha}=\{X\in\fg:\ [H,X]=\pm\alpha(H)X\ \ \forall H\in\fa\}$. Then
\begin{equation}\label{eq:decomp}
\fg=\fn\oplus\fq,\qquad\fn=\bigoplus_{\alpha\in\Sigma^+}\fg_\alpha,\qquad\fq=\fa\oplus\fm\oplus\bigoplus_{\alpha\in\Sigma^+}\fg_{-\alpha},
\end{equation}
and $\fa$ commutes with $\fa\oplus\fm$. We define
\begin{equation*}
\Am=\{\exp(H)\,:\,H\in\fa,\ \alpha(H)\leq0\ \ \forall\alpha\in\Sigma^+\}.
\end{equation*}
For $a\in\Am$, the map $n\mapsto a^{-1}na$ does not contract any direction of $N$. Since $xna=xa(a^{-1}na)$, the set $\{xna:\ n\in B\}$, where $B\subset N$, is thus an expanding translate of the piece $\{xn:\ n\in B\}$ of the orbit $xN$. We fix a Haar measure $dn$ on $N$.

Let $V\neq\{0\}$ be a closed $\rho(G)$-invariant subspace of $L^2_0(\Gamma\backslash G)$. For $a\in A$, let $\Phi_V(a)$ be the smallest number such that
\begin{equation}\label{eq:mc}
\bigabs{\inn{\rho(a)u}{v}}\leq\Phi_V(a)\,\bigl(\dim\spn\rho(K)u\cdot\dim\spn\rho(K)v\bigr)^{1/2}\norm u\,\norm v
\end{equation}
for all $K$-finite vectors $u,v\in V$. By the Cauchy-Schwarz inequality, $\Phi_V(a)\leq1$, and since $\rho$ is unitary, $\Phi_V(a^{-1})=\Phi_V(a)$.

\subsection{Sobolev norms}
Fix a basis $X_1,\dots,X_{\dim\fg}$ of $\fg$. For an integer $m\geq0$, let $\scrD_m$ be the set of monomials $X_{i_1}X_{i_2}\cdots X_{i_l}$ of order $l\leq m$ in the universal enveloping algebra of $\fg$; the monomial of order zero is the identity. Let $V^\infty$ be the space of smooth vectors of $V$. For $v\in V^\infty$ we define
\begin{equation*}
\norm v_{\scrS^m}^2=\sum_{D\in\scrD_m}\norm{d\rho(D)v}^2,
\end{equation*}
where $d\rho(X)v=\frac{d}{dt}\big|_{t=0}\rho(\exp(tX))v$ for $X\in\fg$. The completion of $V^\infty$ with respect to $\norm\cdot_{\scrS^m}$ is denoted $\scrS^m(V)$.

Similarly, fix a basis $U_1,\dots,U_p$ of $\fn$ consisting of elements of the spaces $\fg_\alpha$, $\alpha\in\Sigma^+$, and let $\scrL_m$ be the set of monomials of order at most $m$ in this basis. An element $U\in\fn$ acts on $C^\infty(N)$ by $(U\psi)(n)=\frac{d}{dt}\big|_{t=0}\psi(n\exp(tU))$. For an open, relatively compact subset $B$ of $N$ and $\chi\in C_c^\infty(B)$, let
\begin{equation*}
\norm\chi_{W^{m,1}(B)}=\sum_{L\in\scrL_m}\int_B\abs{(L\chi)(n)}\,dn,
\end{equation*}
and let $W^{m,1}_0(B)$ be the completion of $C_c^\infty(B)$ with respect to this norm.

Finally, let $r=\lfloor\frac12\dim G\rfloor+1$. Elements of $V^\infty$ are smooth functions on $\Gamma\backslash G$, and we define the height function
\begin{equation*}
\scrY_\Gamma^V(x)=\sup\bigl\{\abs{h(x)}\,:\,h\in V^\infty,\ \norm h_{\scrS^r}\leq1\bigr\}\qquad(x\in\Gamma\backslash G).
\end{equation*}
In other words, $\scrY_\Gamma^V(x)$ is the smallest number such that
\begin{equation}\label{eq:point}
\abs{h(x)}\leq\scrY_\Gamma^V(x)\norm h_{\scrS^r}\qquad\forall h\in V^\infty.
\end{equation}
The invariant height function of \cite[Section 4.2]{Edw} is defined by
\begin{equation}\label{eq:YG}
\scrY_\Gamma(x)=\sup\Bigl\{\Bigl(\int_\Omega\abs{h(xg)}^2\,dg\Bigr)^{1/2}:\ h\in L^2(\Gamma\backslash G),\ \norm h=1\Bigr\},
\end{equation}
where $\Omega$ is a fixed compact, symmetric neighbourhood of the identity in $G$ and $dg$ is a Haar measure on $G$. Since $r>\frac12\dim G$, the Sobolev inequality gives $\scrY_\Gamma^V(x)\leq C_\Omega\scrY_\Gamma(x)$ for all $x\in\Gamma\backslash G$, where $C_\Omega$ does not depend on $x$ or $V$; cf.\ \cite[(44)]{Edw}.

\subsection{Results}
Let
\begin{equation}\label{eq:orders}
s=\bigl\lfloor\tfrac12\dim K\bigr\rfloor+1,\qquad r=\bigl\lfloor\tfrac12\dim G\bigr\rfloor+1,\qquad m_1=2r+s,\qquad m_2=2r.
\end{equation}

\begin{thm}\label{thm:main}
Let $B$ be an open, relatively compact subset of $N$. There exists a constant $C>0$ such that
\begin{equation}\label{eq:main}
\Bigabs{\int_N\chi(n)f(xna)\,dn}\leq C\,\Phi_V(a)\,\scrY_\Gamma^V(x)\,\norm\chi_{W^{m_2,1}(B)}\,\norm f_{\scrS^{m_1}}
\end{equation}
for all $a\in\Am$, $x\in\Gamma\backslash G$, $f\in \scrS^{m_1}(V)$, and $\chi\in W^{m_2,1}_0(B)$. The constant $C$ depends only on $G$, $K$, $P$, $B$, and the choices of bases and Haar measures.
\end{thm}
Here the elements of $\scrS^{m_1}(V)$ are identified with their continuous representatives, which exist since $m_1>\frac12\dim G$.

Following \cite[Definitions 1.1 and 1.2]{Edw}, we formulate the result in terms of rates of decay of matrix coefficients.

\begin{cor}\label{cor:rates}
Let $B$ be an open, relatively compact subset of $N$, and let $q\geq0$, $C_0>0$.
\begin{enumerate}
\item Let $Y\in\fa$ be such that $\alpha(Y)>0$ for all $\alpha\in\Sigma^+$, and let $g_t=\exp(tY)$. Suppose that $\Phi_V(g_t)\leq C_0(1+\abs t^q)e^{-\eta\abs t}$ for some $\eta>0$ and all $t\in\RR$. Then
\begin{equation*}
\Bigabs{\int_N\chi(n)f(xng_t)\,dn}\leq C\,C_0\,\scrY_\Gamma^V(x)\,\norm\chi_{W^{m_2,1}(B)}\,\norm f_{\scrS^{m_1}}(1+\abs t^q)e^{\eta t}\qquad\forall t\leq0.
\end{equation*}
\item Let $\norm\cdot_\fa$ be a norm on $\fa$ such that $\Phi_V(\exp(H))\leq C_0(1+\norm H_\fa^q)e^{-\norm H_\fa}$ for all $H\in\fa$ with $\exp(H)\in\Am$. Then
\begin{equation*}
\Bigabs{\int_N\chi(n)f\bigl(xn\exp(H)\bigr)\,dn}\leq C\,C_0\,\scrY_\Gamma^V(x)\,\norm\chi_{W^{m_2,1}(B)}\,\norm f_{\scrS^{m_1}}(1+\norm H_\fa^q)e^{-\norm H_\fa}
\end{equation*}
for all $H\in\fa$ with $\exp(H)\in\Am$.
\end{enumerate}
Both estimates hold for all $x\in\Gamma\backslash G$, $f\in \scrS^{m_1}(V)$, and $\chi\in W^{m_2,1}_0(B)$, and $C$ is the constant of Theorem \ref{thm:main}.
\end{cor}
\begin{proof}
In (i) we have $g_t\in\Am$ for $t\leq0$. Both statements are thus immediate from Theorem \ref{thm:main}.
\end{proof}

The estimates of Corollary \ref{cor:rates} should be compared with \cite[Theorems 1 and 2]{Edw}, where $\Gamma$ is assumed to satisfy the assumptions of Langlands. In both theorems, the right-hand side contains $\scrY_\Gamma(x)^2$ in place of $\scrY_\Gamma^V(x)$, and the $L^\infty$-norms of the derivatives of $\chi$ in place of the $L^1$-norms. Note that $\scrY_\Gamma^V(x)\leq C\scrY_\Gamma(x)\leq C^2\scrY_\Gamma(x)^2$, where $C$ does not depend on $x$ or $V$; the second inequality follows by taking $h=1$ in \eqref{eq:YG}. The estimate \cite[(3)]{Edw}, which corresponds to (i), holds with a possibly larger exponent in place of $q$, and with unspecified $m_1$ and $m_2$. The estimate \cite[(5)]{Edw}, which corresponds to (ii), has $e^{-(1-c\varepsilon)\norm H_\fa}$ in place of $e^{-\norm H_\fa}$, where $\varepsilon>0$ can be chosen arbitrarily small, but where $m_1$ and $m_2$ tend to infinity as $\varepsilon\to0$. The proofs in \cite{Edw} use a generalization of an identity of Burger \cite[Lemma 1]{Burger}; cf.\ \cite[Propositions 9 and 11]{Edw}. The proof given here uses only integration by parts on $N$ and the decay of matrix coefficients.

\begin{rmk}\label{rmk:mixing}
The strength of Theorem \ref{thm:main} depends on what is known about $\Phi_V$. We give two examples with $V=L^2_0(\Gamma\backslash G)$.
\begin{enumerate}
\item Let $G=\SL(d,\RR)$ with $d\geq3$, let $\Gamma$ be any lattice in $G$, and let $a=\diag(e^{\xi_1},\dots,e^{\xi_d})\in G$. Let $\xi_1^*\geq\dots\geq \xi_d^*$ be the numbers $\xi_1,\dots,\xi_d$ in decreasing order. Conjugating $a$ by a signed permutation matrix in $K=\mathrm{SO}(d)$ does not change $\Phi_V(a)$; we may therefore replace $a$ by $\diag(e^{\xi_1^*},\dots,e^{\xi_d^*})$. The roots $\diag(\xi_1,\dots,\xi_d)\mapsto\xi_i-\xi_{d+1-i}$, $1\leq i\leq d/2$, form a strongly orthogonal system, and Oh's theorem \cite[Theorem 1.1]{Oh} for this system gives
\begin{equation*}
\Phi_V(a)\leq C_d\,\bigl(1+\max_i\abs{\xi_i}\bigr)^{\lfloor d/2\rfloor}\exp\Bigl(-\frac12\sum_{1\leq i\leq d/2}(\xi_i^*-\xi_{d+1-i}^*)\Bigr),
\end{equation*}
where $C_d$ depends only on $d$. The sum in the exponent is positive if $a\neq e$. In particular, for every standard parabolic subgroup $P$, Theorem \ref{thm:main} gives exponential decay which is uniform up to the walls of $\Am$.
\item Let $G=G_1\times G_2$ and $\Gamma=\Gamma_1\times\Gamma_2$, where $\Gamma_i$ is a lattice in the non-compact group $G_i$. If $a\in G_1$, then $\rho(a)f=f$ for every function $f$ that depends only on the second factor. Since there are non-zero $K$-invariant functions of this type in $L^2_0(\Gamma\backslash G)$, we have $\Phi_V(a)=1$. Elements of this type can occur on the walls of $\Am$. The assumption in (ii) of Corollary \ref{cor:rates} is then not satisfied for this $V$.
\end{enumerate}
\end{rmk}

\section{Preliminaries}

\subsection{Sobolev norms and point evaluation}
In the following, $C$ denotes a positive constant that may differ from one occurrence to the next. Unless otherwise stated, it depends only on the quantities listed in Theorem \ref{thm:main}.

\begin{lem}\label{lem:transl}
Let $\Theta$ be a compact subset of $G$ and $m\geq0$. There exists a constant $C_{\Theta,m}$ such that $\norm{\rho(g)v}_{\scrS^m}\leq C_{\Theta,m}\norm v_{\scrS^m}$ for all $g\in\Theta$ and $v\in V^\infty$.
\end{lem}
\begin{proof}
For $X\in\fg$ we have $d\rho(X)\rho(g)=\rho(g)d\rho(\Ad(g^{-1})X)$. Hence, for $D\in\scrD_m$, the vector $d\rho(D)\rho(g)v$ is $\rho(g)$ applied to a linear combination of the vectors $d\rho(D')v$, $D'\in\scrD_m$, with coefficients that are continuous functions of $g$. Since $\rho(g)$ is unitary, the lemma follows.
\end{proof}

\begin{lem}\label{lem:point}
We have $0<\scrY_\Gamma^V(x)<\infty$ for all $x\in\Gamma\backslash G$, and $\scrY_\Gamma^V$ is bounded on compact subsets of $\Gamma\backslash G$.
\end{lem}
\begin{proof}
If $\scrY_\Gamma^V(x)=0$, then $h(x)=0$ for all $h\in V^\infty$. Since $\rho(g)h\in V^\infty$ for all $g\in G$, we then have $h(xg)=0$ for all $h\in V^\infty$ and $g\in G$, and hence $V^\infty=\{0\}$. This is a contradiction, since $V\neq\{0\}$ and $V^\infty$ is dense in $V$.

Let $\Omega$ and $dg$ be as in \eqref{eq:YG}, let $\Theta\subset G$ be compact, and let $x=\Gamma g_0$ with $g_0\in\Theta$. Two elements $g,g'\in\Omega$ satisfy $xg=xg'$ if and only if $g'\in(g_0^{-1}\Gamma g_0)g$. For a given $g$, the number of such $g'$ is therefore at most $\#(\Gamma\cap\Theta\Omega\Omega^{-1}\Theta^{-1})$, which is finite. Consequently, there exists a constant $C_\Theta$ such that
\begin{equation}\label{eq:mult}
\int_\Omega\abs{h(xg)}^2\,dg\leq C_\Theta^2\norm h^2\qquad\forall h\in L^2(\Gamma\backslash G),\ x\in\Gamma\Theta.
\end{equation}
Let $h\in V^\infty$ and define $\varphi\in C^\infty(G)$ by $\varphi(g)=h(xg)$. For $D\in\scrD_r$, acting on $C^\infty(G)$ by left-invariant differential operators, we have $(D\varphi)(g)=(d\rho(D)h)(xg)$. Since $r>\frac12\dim G$, the Sobolev inequality on the interior of $\Omega$ and \eqref{eq:mult} give
\begin{equation*}
\abs{h(x)}=\abs{\varphi(e)}\leq C_\Omega\Bigl(\sum_{D\in\scrD_r}\int_\Omega\abs{(d\rho(D)h)(xg)}^2\,dg\Bigr)^{1/2}\leq C_\Omega C_\Theta\norm h_{\scrS^r}\qquad\forall x\in\Gamma\Theta.
\end{equation*}
Hence $\scrY_\Gamma^V\leq C_\Omega C_\Theta$ on $\Gamma\Theta$.
\end{proof}
By \eqref{eq:point} and Lemma \ref{lem:point}, a Cauchy sequence in $V^\infty$ with respect to $\norm\cdot_{\scrS^m}$, $m\geq r$, converges uniformly on compact subsets of $\Gamma\backslash G$. In particular, every element of $\scrS^m(V)$, $m\geq r$, has a continuous representative, and \eqref{eq:point} holds for all $h\in \scrS^r(V)$.

\subsection{Matrix coefficients of smooth vectors}
The following lemma is well-known; cf., e.g., \cite[Lemma 4]{Edw}. We include the proof in order to keep track of the order of the Sobolev norms.

\begin{lem}\label{lem:mixing}
For all $a\in A$ and $u,v\in V^\infty$ we have
\begin{equation}\label{eq:mixing}
\bigabs{\inn{\rho(a)u}{v}}\leq C\,\Phi_V(a)\norm u_{\scrS^s}\norm v_{\scrS^s}.
\end{equation}
\end{lem}
\begin{proof}
Let $Y_1,\dots,Y_{\dim\fk}$ be a basis of $\fk$ that is orthonormal with respect to an $\Ad(K)$-invariant inner product, and let $\Delta_K=-\sum_iY_i^2$. For an irreducible representation $\tau$ of $K$, let $\lambda_\tau\geq0$ be the scalar by which $\Delta_K$ acts on $\tau$, and let $\pi_\tau$ be the orthogonal projection of $V$ onto its $\tau$-isotypic subspace. By the Peter-Weyl theorem, $L^2(K)$ is the direct sum over $\tau$ of spaces of dimension $(\dim\tau)^2$ on which $\Delta_K$ acts by $\lambda_\tau$. Since $2s>\dim K$, Weyl's law for $\Delta_K$ gives
\begin{equation*}
\sum_\tau(\dim\tau)^2(1+\lambda_\tau)^{-s}<\infty.
\end{equation*}
For $u\in V^\infty$, the space $\spn\rho(K)\pi_\tau u$ is a quotient of the space of matrix coefficients of $\tau$; its dimension is thus at most $(\dim\tau)^2$. In particular, $\pi_\tau u$ is $K$-finite. The Cauchy-Schwarz inequality gives
\begin{equation*}
\sum_\tau\dim\tau\,\norm{\pi_\tau u}\leq C\Bigl(\sum_\tau(1+\lambda_\tau)^s\norm{\pi_\tau u}^2\Bigr)^{1/2}=C\,\inn{d\rho((1+\Delta_K)^s)u}{u}^{1/2}\leq C\norm u_{\scrS^s}.
\end{equation*}
In the last step we have expanded $(1+\Delta_K)^s$ into monomials of even order at most $2s$ in the $Y_i$. Since the operators $d\rho(Y_i)$ are skew-symmetric, half of the factors of each monomial can be moved to the other side of the inner product. We now apply \eqref{eq:mc} to $\pi_\tau u$ and $\pi_\sigma v$ and sum over $\tau$ and $\sigma$:
\begin{equation*}
\bigabs{\inn{\rho(a)u}{v}}\leq\Phi_V(a)\sum_\tau\dim\tau\,\norm{\pi_\tau u}\sum_\sigma\dim\sigma\,\norm{\pi_\sigma v}\leq C\,\Phi_V(a)\norm u_{\scrS^s}\norm v_{\scrS^s}.\qedhere
\end{equation*}
\end{proof}

\section{Derivatives of the averages}\label{sec:deriv}
For $a\in\Am$, $\psi\in C_c^\infty(N)$, and $h\in V^\infty$ we define
\begin{equation*}
I_a(\psi,h)=\int_N\psi(n)\rho(na)h\,dn.
\end{equation*}
Since $n\mapsto\rho(na)h$ is a smooth map from $N$ to $V^\infty$ and $\psi$ has compact support, $I_a(\psi,h)\in V^\infty$, and the operators $d\rho(X)$, $X\in\fg$, can be applied under the integral sign. By Lemma \ref{lem:point}, the same holds for evaluation at a point, i.e.
\begin{equation}\label{eq:eval}
I_a(\psi,h)(x)=\int_N\psi(n)h(xna)\,dn\qquad\forall x\in\Gamma\backslash G.
\end{equation}

Let $Z_1,\dots,Z_{p'}$ be a basis of $\fq$ such that each $Z_j$ is an element of one of the spaces $\fa$, $\fm$, or $\fg_{-\alpha}$, $\alpha\in\Sigma^+$. By \eqref{eq:decomp}, for each $j$ there exists $\alpha_j\in\Sigma^+\cup\{0\}$ such that $[H,Z_j]=-\alpha_j(H)Z_j$ for all $H\in\fa$. Hence, for $a=\exp(H)$,
\begin{equation}\label{eq:contr}
\Ad(a^{-1})Z_j=e^{\alpha_j(H)}Z_j,\qquad\text{where }0<e^{\alpha_j(H)}\leq1\text{ if }a\in\Am.
\end{equation}
For $X\in\fg$ and $n\in N$ we write
\begin{equation}\label{eq:coeff}
\Ad(n^{-1})X=\sum_{i=1}^pc_{X,i}(n)U_i+\sum_{j=1}^{p'}b_{X,j}(n)Z_j.
\end{equation}
The functions $c_{X,i}$ and $b_{X,j}$ are smooth on $N$ and do not depend on $a$.

\begin{lem}\label{lem:one}
Let $X\in\fg$, $a=\exp(H)\in\Am$, $\psi\in C_c^\infty(N)$, and $h\in V^\infty$. Then
\begin{equation}\label{eq:one}
d\rho(X)I_a(\psi,h)=-\sum_{i=1}^pI_a\bigl(U_i(c_{X,i}\psi),h\bigr)+\sum_{j=1}^{p'}e^{\alpha_j(H)}I_a\bigl(b_{X,j}\psi,d\rho(Z_j)h\bigr).
\end{equation}
\end{lem}
\begin{proof}
For $n\in N$ we have $\exp(tX)n=n\exp(t\Ad(n^{-1})X)$. By \eqref{eq:coeff},
\begin{equation*}
d\rho(X)\rho(na)h=\sum_ic_{X,i}(n)\frac{d}{dt}\Big|_{t=0}\rho\bigl(n\exp(tU_i)a\bigr)h+\sum_jb_{X,j}(n)\frac{d}{dt}\Big|_{t=0}\rho\bigl(n\exp(tZ_j)a\bigr)h.
\end{equation*}
We multiply by $\psi(n)$ and integrate over $N$. In the first sum we use that $N$ is unimodular, and hence $\int_N(U_i\phi)(n)\,dn=0$ for every compactly supported smooth function $\phi$ from $N$ to $V^\infty$. Taking $\phi(n)=c_{X,i}(n)\psi(n)\rho(na)h$ gives the first sum in \eqref{eq:one}. In the second sum, $\exp(tZ_j)a=a\exp(t\Ad(a^{-1})Z_j)$, and \eqref{eq:contr} gives
\begin{equation*}
\frac{d}{dt}\Big|_{t=0}\rho\bigl(n\exp(tZ_j)a\bigr)h=e^{\alpha_j(H)}\rho(na)d\rho(Z_j)h.\qedhere
\end{equation*}
\end{proof}

Let $\scrE_m$ be the set of monomials of order at most $m$ in $Z_1,\dots,Z_{p'}$, and denote the order of a monomial $D$ by $\abs D$.

\begin{lem}\label{lem:all}
Let $B$ be an open, relatively compact subset of $N$, $k\geq0$, and $D\in\scrD_k$. For all $a\in\Am$, $\chi\in C_c^\infty(B)$, and $f\in V^\infty$ we have
\begin{equation}\label{eq:all}
d\rho(D)I_a(\chi,f)=\sum_{\substack{L\in\scrL_k,\ E\in\scrE_k\\\abs L+\abs E\leq k}}I_a\bigl(c_{L,E}\,L\chi,\,d\rho(E)f\bigr),
\end{equation}
where the functions $c_{L,E}\in C^\infty(N)$ depend on $D$ and $a$, but not on $\chi$ and $f$. For every monomial $L'$ in $U_1,\dots,U_p$, the function $\abs{L'c_{L,E}}$ is bounded on $B$ by a constant that does not depend on $a$.
\end{lem}
\begin{proof}
We use induction on the order of $D$. For $D=1$ there is nothing to prove. Suppose that the lemma holds for $D$, and let $X$ be one of the basis elements $X_1,\dots,X_{\dim\fg}$. We apply Lemma \ref{lem:one} to each term on the right-hand side of \eqref{eq:all}. Since
\begin{equation*}
U_i\bigl(c_{X,i}c_{L,E}L\chi\bigr)=U_i\bigl(c_{X,i}c_{L,E}\bigr)L\chi+c_{X,i}c_{L,E}\,U_iL\chi,
\end{equation*}
$d\rho(XD)I_a(\chi,f)$ is a sum of terms of the stated form, with $\abs L+\abs E\leq\abs D+1$. The new coefficients are sums of functions of the form $-U_i(c_{X,i}c_{L,E})$, $-c_{X,i}c_{L,E}$, and $e^{\alpha_j(H)}b_{X,j}c_{L,E}$. The claim regarding their derivatives follows from the induction hypothesis, since $0<e^{\alpha_j(H)}\leq1$, and since $c_{X,i}$ and $b_{X,j}$ are smooth on the compact set $\overline B$ and do not depend on $a$.
\end{proof}

\begin{prop}\label{prop:weak}
Let $B$ be an open, relatively compact subset of $N$ and $k\geq0$. There exists a constant $C_{B,k}$ such that
\begin{equation}\label{eq:weak}
\bigabs{\inn{d\rho(D)I_a(\chi,f)}{w}}\leq C_{B,k}\,\Phi_V(a)\,\norm\chi_{W^{k,1}(B)}\norm f_{\scrS^{k+s}}\norm w_{\scrS^s}
\end{equation}
for all $D\in\scrD_k$, $a\in\Am$, $\chi\in C_c^\infty(B)$, and $f,w\in V^\infty$.
\end{prop}
\begin{proof}
By Lemma \ref{lem:all}, it suffices to bound
\begin{equation*}
\inn{I_a(c_{L,E}L\chi,d\rho(E)f)}{w}=\int_Bc_{L,E}(n)(L\chi)(n)\,\inn{\rho(a)d\rho(E)f}{\rho(n^{-1})w}\,dn
\end{equation*}
for $L\in\scrL_k$ and $E\in\scrE_k$. By Lemmas \ref{lem:mixing} and \ref{lem:transl}, the inner product in the integrand is bounded in absolute value by
\begin{equation*}
C\,\Phi_V(a)\norm{d\rho(E)f}_{\scrS^s}\norm{\rho(n^{-1})w}_{\scrS^s}\leq C_{B,k}\,\Phi_V(a)\norm f_{\scrS^{k+s}}\norm w_{\scrS^s}\qquad\forall n\in B.
\end{equation*}
Since $c_{L,E}$ is bounded on $B$ uniformly in $a$, integrating over $B$ gives the proposition.
\end{proof}

Note that the order of the norm of $w$ in \eqref{eq:weak} does not depend on $k$.

\section{Proof of Theorem \ref{thm:main}}\label{sec:proof}

\begin{prop}\label{prop:strong}
Let $B$ be an open, relatively compact subset of $N$. Then
\begin{equation}\label{eq:strong}
\norm{I_a(\chi,f)}_{\scrS^r}\leq C\,\Phi_V(a)\,\norm\chi_{W^{2r,1}(B)}\norm f_{\scrS^{2r+s}}
\end{equation}
for all $a\in\Am$, $\chi\in C_c^\infty(B)$, and $f\in V^\infty$.
\end{prop}
\begin{proof}
Write $F=I_a(\chi,f)$. For $D=X_{i_1}\cdots X_{i_l}\in\scrD_r$, let $D^*=(-1)^lX_{i_l}\cdots X_{i_1}$. Since the operators $d\rho(X_i)$ are skew-symmetric on $V^\infty$, we have
\begin{equation*}
\norm{d\rho(D)F}^2=\inn{d\rho(D^*D)F}{F}.
\end{equation*}
Up to sign, $D^*D$ is an element of $\scrD_{2r}$. Proposition \ref{prop:weak}, with $k=2r$ and $w=F$, thus gives
\begin{equation*}
\norm{d\rho(D)F}^2\leq C\,\Phi_V(a)\,\norm\chi_{W^{2r,1}(B)}\norm f_{\scrS^{2r+s}}\norm F_{\scrS^s}.
\end{equation*}
We have $s\leq r$, and hence $\norm F_{\scrS^s}\leq\norm F_{\scrS^r}$. Summing over $D\in\scrD_r$, we obtain
\begin{equation*}
\norm F_{\scrS^r}^2\leq C\,\Phi_V(a)\,\norm\chi_{W^{2r,1}(B)}\norm f_{\scrS^{2r+s}}\norm F_{\scrS^r}.
\end{equation*}
Since $\norm F_{\scrS^r}<\infty$, this proves \eqref{eq:strong}.
\end{proof}

\begin{proof}[Proof of Theorem \ref{thm:main}]
If $f\in V^\infty$ and $\chi\in C_c^\infty(B)$, then \eqref{eq:main} follows from \eqref{eq:eval}, \eqref{eq:point}, and Proposition \ref{prop:strong}, since $m_1=2r+s$ and $m_2=2r$.

In general, let $f_i\in V^\infty$ and $\chi_i\in C_c^\infty(B)$ be sequences converging to $f$ in $\scrS^{m_1}(V)$ and to $\chi$ in $W_0^{m_2,1}(B)$, respectively. Let $x\in\Gamma\backslash G$ and $a\in\Am$. The set $x\overline Ba$ is compact, and thus $f_i\to f$ uniformly on this set by Lemma \ref{lem:point}. Since $\chi_i\to\chi$ in $L^1(B)$, we have
\begin{equation*}
\lim_{i\to\infty}\int_N\chi_i(n)f_i(xna)\,dn=\int_N\chi(n)f(xna)\,dn,
\end{equation*}
and \eqref{eq:main} for $f$ and $\chi$ follows from \eqref{eq:main} for $f_i$ and $\chi_i$.
\end{proof}

\begin{rmk}[Smaller Sobolev orders]\label{rmk:split}
In the proof of Proposition \ref{prop:strong}, all of the derivatives were moved to one side of the inner product. The orders $m_1$ and $m_2$ can be reduced by moving only some of them. Let $D\in\scrD_r$ be of order $l$, and write $D=D_1D_2$, where $D_1$ and $D_2$ are monomials with $\abs{D_1}=\min(s,l)$. Then
\begin{equation*}
\norm{d\rho(D)F}^2=\inn{d\rho(D_1^*D)F}{d\rho(D_2)F},\qquad\abs{D_1}+l\leq r+s.
\end{equation*}
Moreover, $s+\abs{D_2}=\max(s,l)\leq r$, and hence $\norm{d\rho(D_2)F}_{\scrS^s}\leq C\norm F_{\scrS^r}$. Proposition \ref{prop:weak}, now with $k=r+s$ and $w=d\rho(D_2)F$, gives
\begin{equation*}
\norm{d\rho(D)F}^2\leq C\,\Phi_V(a)\,\norm\chi_{W^{r+s,1}(B)}\norm f_{\scrS^{r+2s}}\norm F_{\scrS^r}.
\end{equation*}
Summing over $D$ and dividing by $\norm F_{\scrS^r}$ as before, we obtain
\begin{equation*}
\norm{I_a(\chi,f)}_{\scrS^r}\leq C\,\Phi_V(a)\,\norm\chi_{W^{r+s,1}(B)}\norm f_{\scrS^{r+2s}}.
\end{equation*}
Theorem \ref{thm:main} and Corollary \ref{cor:rates} therefore hold with
\begin{equation*}
m_1=r+2s,\qquad m_2=r+s.
\end{equation*}
The rate $\Phi_V(a)$ is the same in both cases. We do not claim that these orders are optimal.
\end{rmk}

\begin{rmk}\label{rmk:cancel}
It is essential for the rate that the norm of $F$ on the right-hand side of the estimates above can be cancelled. If one instead applies Proposition \ref{prop:weak} to $\inn{d\rho(D)F}{d\rho(D)F}$ with $k=r$ and $w=d\rho(D)F$, the result is
\begin{equation*}
\norm F_{\scrS^r}^2\leq C\,\Phi_V(a)\,\norm\chi_{W^{r,1}(B)}\norm f_{\scrS^{r+s}}\norm F_{\scrS^{r+s}}.
\end{equation*}
Here the norm on the right-hand side is stronger than the one on the left-hand side. By Lemma \ref{lem:all} and the unitarity of $\rho$ we have $\norm F_{\scrS^{r+s}}\leq C\norm\chi_{W^{r+s,1}(B)}\norm f_{\scrS^{r+s}}$, and this only gives a bound for $\norm F_{\scrS^r}$ with $\Phi_V(a)^{1/2}$ in place of $\Phi_V(a)$.
\end{rmk}

\begin{rmk}\label{rmk:KM}
Effective results of this type, for flows with exponential decay of matrix coefficients, were proved earlier by Kleinbock and Margulis; cf.\ \cite[Proposition 2.4.8]{KM1} and \cite[Theorem 2.3]{KM2}. Their proof uses Margulis' thickening technique: the average over $B$ is compared with an average over a neighbourhood of $B$ in $G$ of width $\delta$ in the directions of $\fq$. The difference is bounded by $\delta$ times the Lipschitz constant of $f$, and the average over the neighbourhood is bounded by a negative power of $\delta$ times the decay of the matrix coefficients. Choosing $\delta$ optimally gives an exponential rate which is smaller than that of the matrix coefficients. In the proof above, the derivatives of $I_a(\chi,f)$ in the directions of $\fq$ are not only bounded; by Lemma \ref{lem:one}, they are again averages of the same type, and Proposition \ref{prop:weak} applies to them. No parameter $\delta$ is needed. On the other hand, \cite[Theorem 2.3]{KM2} requires fewer derivatives of $f$ and $\chi$, together with a bound for the Lipschitz constant of $f$.
\end{rmk}

\section*{Declaration of AI use}

The proof of Theorem \ref{thm:main} was generated by GPT Astra 6.3 (OpenAI), in the course of a discussion of how to improve various aspects of \cite{Edw}. That proof uses the splitting in Remark \ref{rmk:split}. Claude Opus 5.6 (Anthropic) was used to check the argument, to simplify it to the version without the splitting that is given in Section \ref{sec:proof}, to formulate the result in terms of the function $\Phi_V$, and to write the text of the article.

\end{document}